\documentclass[11pt]{amsart}
\usepackage[T1]{fontenc}
\usepackage[utf8]{inputenc}
\usepackage{lmodern}
\usepackage[margin=1.15in]{geometry}
\usepackage{amssymb,mathtools,microtype}
\usepackage{enumitem}
\usepackage[hidelinks]{hyperref}

\newtheorem{theorem}{Theorem}[section]
\newtheorem{proposition}[theorem]{Proposition}

\newtheorem{corollary}[theorem]{Corollary}
\theoremstyle{definition}
\newtheorem{example}[theorem]{Example}
\theoremstyle{remark}

\numberwithin{equation}{section}
\makeatletter
\renewcommand{\@secnumfont}{\bfseries}
\renewcommand{\section}{\@startsection{section}{1}{\z@}%
  {.7\linespacing\@plus\linespacing}{.5\linespacing}%
  {\normalfont\bfseries\raggedright}}
\makeatother

\newcommand{\La}{\Lambda}
\newcommand{\Ls}{\Lambda^{!}}
\newcommand{\as}{\alpha^{!}}
\newcommand{\oL}{\otimes_{\Lambda_0}}
\DeclareMathOperator{\Tor}{Tor}
\DeclareMathOperator{\Ext}{Ext}
\DeclareMathOperator{\Hom}{Hom}
\DeclareMathOperator{\Ker}{Ker}
\DeclareMathOperator{\rad}{rad}
\DeclareMathOperator{\tr}{tr}
\DeclareMathOperator{\Coker}{Coker}

\title[The Extension Conjecture for Koszul algebras]{The Extension Conjecture for Koszul algebras with radical cube zero}
\author{Ales Bouhada}

\begin{document}

\begin{abstract}
Let $\La$ be a finite-dimensional Koszul algebra, and let $S$ be a simple $\La$-module with $\Ext^1_\La(S,S)\neq0$. We show that $\Ext^n_\La(S,S)\neq0$ for all $n\geq1$ if the radical of $\La$ has cube zero, so that the Extension Conjecture holds for such algebras. For Koszul algebras of arbitrary Loewy length, we obtain the same conclusion under a finiteness condition on the modules over the Koszul dual generated by the powers of a loop. This covers the known case where the Koszul dual is left or right noetherian.


\end{abstract}

\maketitle

\section{Introduction}

If a finite-dimensional algebra over an algebraically closed field has finite global dimension, then its quiver has no loops. This was known as the no loop conjecture, and it was proved by Igusa \cite{I}, more generally for elementary algebras over any field. He deduced it from a theorem of Lenzing \cite{L}, by which every nilpotent element of a noetherian ring of finite global dimension is a sum of commutators. The corresponding statement for a single simple module $S$ over an algebra $\La$, the strong no loop conjecture, asserts that $S$ has infinite projective dimension as soon as $\Ext^1_\La(S,S)\neq0$. Over an algebraically closed field it is a theorem of Igusa, Liu and Paquette \cite{ILP}.

It is natural to ask whether the infinite projective dimension of $S$ can already be seen from the extensions of $S$ by itself. Green, Solberg and Zacharia \cite{GSZ} showed that $\Ext^n_\La(S,S)\neq0$ for all $n\geq1$ if some power of a loop at the vertex of $S$ is a minimal relation, and Liu and Morin \cite{LM} obtained the same conclusion for special biserial algebras. One cannot expect this in general: in an example of Happel, given in \cite{GSZ}, there is a loop but $\Ext^3_\La(S,S)=0$. Liu and Morin therefore conjectured that, over any artin algebra, $\Ext^1_\La(S,S)\neq0$ implies $\Ext^n_\La(S,S)\neq0$ for infinitely many $n$. This is the Extension Conjecture; see \cite{ILP}. Besides special biserial algebras, it is known for monomial algebras \cite{GSZ,ILP} and for finite-dimensional Koszul algebras with left or right noetherian Koszul dual \cite{BHLL}, but it is open in general.

In this paper we consider a finite-dimensional Koszul algebra $\La$ whose Koszul dual $\Ls$ need not be noetherian. We show that if $\rad^3\La=0$, then a loop at the vertex of $S$ gives nonzero extensions of $S$ by itself in every positive degree; see Theorem~\ref{thm:main}. The reason is that $\Ls$ then has global dimension at most two, so that the kernels of the maps given by the powers of a loop are projective. For larger Loewy length these kernels need not be projective, and we use instead the trace of Hattori and Stallings, as in \cite{I,ILP,L}. This gives a criterion, Proposition~\ref{prop:trace}, which contains the noetherian case of \cite{BHLL}.

\section{Preliminaries}

Throughout, $k$ is a field and $Q$ is a finite quiver with set of vertices $Q_0$. We compose paths from right to left, so that $\beta\alpha$ is the path $\alpha$ followed by $\beta$. Let $kQ_2$ be the subspace of the path algebra $kQ$ spanned by the paths of length two. Let $\La=kQ/I$ be a finite-dimensional algebra, where $I=\langle R\rangle$ is the ideal generated by a subspace $R$ of $kQ_2$. It is graded by the length of paths, and we write $\La=\bigoplus_{i\ge0}\La_i$. We assume that $\La$ is \emph{Koszul}, that is, for every $i\ge0$ the $i$-th term of the minimal graded projective resolution of the $\La$-module $\La_0$ is generated in degree $i$. Since $\La$ is generated by $\La_0$ and $\La_1$, we have $\rad^i\La=\bigoplus_{j\ge i}\La_j$ for all $i\ge0$. The \emph{Loewy length} of $\La$ is the smallest integer $\ell\ge1$ such that $\rad^\ell\La=0$. For $x\in Q_0$ we denote by $e_x$ the trivial path at $x$, and by $S_x$ the simple $\La$-module supported at $x$. Every simple $\La$-module is isomorphic to some $S_x$. We write $\La^{\mathrm{op}}$ for the opposite algebra.

Unless otherwise stated, modules are left modules. Let $A=\bigoplus_{i\ge0}A_i$ be a graded algebra. If $M=\bigoplus_{n\in\mathbb Z}M_n$ is a graded $A$-module and $m\in\mathbb Z$, then $M\langle m\rangle$ is the graded module with $M\langle m\rangle_n=M_{m+n}$. Morphisms of graded modules are homogeneous of degree $0$. We say that $M$ is \emph{bounded below} if $M_n=0$ for $n\ll0$, and we put $A_{\ge1}=\bigoplus_{i\ge1}A_i$.

We now recall the Koszul dual. Let $Q^{\mathrm{op}}$ be the opposite quiver of $Q$. It has an arrow $\alpha^{\mathrm o}:y\to x$ for each arrow $\alpha:x\to y$ of $Q$. Consider the bilinear form $kQ_2\times kQ^{\mathrm{op}}_2\to k$ for which the paths $\beta\alpha$ and the paths $\alpha^{\mathrm o}\beta^{\mathrm o}$ form dual bases, and let $R^\perp\subseteq kQ_2^{\mathrm{op}}$ be the orthogonal of $R$. The Koszul dual of $\La$ is the graded algebra
\[
\Ls=kQ^{\mathrm{op}}/\langle R^\perp\rangle=\bigoplus_{n\ge0}\Ls_n .
\]
We identify $\Ls_0$ with $\La_0=\bigoplus_{x\in Q_0}ke_x$. The class of $\alpha^{\mathrm o}$ in $\Ls_1$ is denoted by $\as$. As $\langle R^\perp\rangle$ is generated in degree two, the elements $\as$, where $\alpha$ runs over the arrows of $Q$, form a basis of $\Ls_1$. In particular, if $\alpha$ is a loop at $x$, then $0\neq\as=e_x\as e_x\in e_x\Ls_1e_x$.

We need the following facts, for which we refer to \cite{BGS}. The minimal graded projective resolution of the $\Ls$-module $\La_0$ has $i$-th term $\Ls\oL\Hom_k(\La_i,k)$, generated in degree $i$. Hence $\Ls$ has finite global dimension, equal to the largest integer $d$ with $\La_d\neq0$. In other words, the Loewy length of $\La$ is $d+1$. Moreover, for every $x\in Q_0$ there are isomorphisms of vector spaces
\begin{equation}\label{eq:ext}
\Ext^n_\La(S_x,S_x)\cong e_x\Ls_ne_x\qquad\text{for all } n\ge0 .
\end{equation}

Let $P$ be a graded projective $\Ls$-module which is bounded below. Then $P\cong\Ls\oL(P/\Ls_{\ge1}P)$. If $P_n=0$ for all $n<n_0$, then $(\Ls_{\ge1}P)_{n_0}=0$, and it follows that the multiplication map
\begin{equation}\label{eq:proj}
\Ls\oL P_{n_0}\longrightarrow P,\qquad u\otimes v\longmapsto uv,
\end{equation}
is injective.

\section{Main results}\label{sec:main}

Let $\La=kQ/I$ be a finite-dimensional Koszul algebra. By \eqref{eq:ext}, the space $\Ext^1_\La(S_x,S_x)$ is nonzero if and only if $Q$ has a loop $\alpha$ at $x$. In this case $(\as)^n$ belongs to $e_x\Ls_ne_x$ for every $n\ge1$. So it is enough to show that $\as$ is not nilpotent. We first do this when $\rad^3\La=0$.

\begin{theorem}\label{thm:main}
Let $\La=kQ/I$ be a finite-dimensional Koszul algebra with $\rad^3\La=0$. If $\alpha$ is a loop at a vertex $x$ of $Q$, then $(\as)^n\ne0$ for all $n\ge1$. Consequently, if $S$ is a simple $\La$-module with $\Ext^1_\La(S,S)\ne0$, then $\Ext^n_\La(S,S)\neq0$ for all $n\ge1$.
\end{theorem}

\begin{proof}
Assume that $\as$ is nilpotent and let $m$ be the smallest positive integer with $(\as)^m=0$. Since $\as\neq0$, we have $m\ge2$. Consider the morphism of graded $\Ls$-modules
\[
\varphi:\Ls e_x\longrightarrow\Ls e_x\langle m-1\rangle,\qquad u\longmapsto u(\as)^{m-1},
\]
and put $K=\Ker\varphi$ and $C=\Coker\varphi$. Since $\rad^3\La=0$, the global dimension of $\Ls$ is at most two. From the exact sequence
\[
0\to K\to\Ls e_x\to\Ls e_x\langle m-1\rangle\to C\to0
\]
it follows that $K$ is projective.

We have $(\Ls e_x)_0=ke_x$ and $\varphi(e_x)=(\as)^{m-1}\neq0$, so $K_n=0$ for all $n\le0$. On the other hand $\varphi(\as)=(\as)^m=0$, so $\as\in K_1$. By \eqref{eq:proj} with $n_0=1$, the multiplication map $\Ls\oL K_1\to K$ is injective. Since $\as=e_x\as$, the line $k\as$ is a $\La_0$-submodule of $K_1$ isomorphic to $\La_0e_x$. Hence $\Ls\oL k\as\cong\Ls e_x\langle-1\rangle$, and by restriction we obtain an injective map
\[
\Ls e_x\langle-1\rangle\longrightarrow K,\qquad u\longmapsto u\as .
\]
This map sends $(\as)^{m-1}$ to $(\as)^m=0$. Therefore $(\as)^{m-1}=0$, which contradicts the choice of $m$.

Now let $S=S_x$ be a simple $\La$-module with $\Ext^1_\La(S,S)\neq0$. Then there is a loop $\alpha$ at $x$, and $(\as)^n$ is a nonzero element of $e_x\Ls_ne_x$ for all $n\ge1$. The last statement follows from \eqref{eq:ext}.
\end{proof}

We illustrate the theorem with a simple example.

\begin{example}
Let $\La=k\langle\alpha,\beta\rangle/(\alpha\beta,\beta\alpha,\alpha^2-\beta^2)$. Then $\rad^3\La=0$, and $\La$ is a Koszul algebra with Koszul dual $\Ls=k\langle\as,\beta^!\rangle/((\as)^2+(\beta^!)^2)$. Although $\alpha^2\neq0$ in $\La$, we have $(\as)^n\neq0$ for all $n\ge1$ by Theorem~\ref{thm:main}.
\end{example}

We now drop the assumption that $\rad^3\La=0$. The kernel $K$ in the proof of Theorem~\ref{thm:main} need not be projective any more, and we replace that argument by one with traces. It requires a finiteness condition at the vertex of the loop.

Fix $x\in Q_0$ and write $e=e_x$. Let $M$ be a graded $\Ls$-module which is bounded below. The minimal graded projective resolution $P_\bullet$ of $M$ has length at most $d$, and $P_i\cong\Ls\oL\Tor_i^{\Ls}(\La_0,M)$. We say that $M$ is \emph{$e$-finite} if the space $\bigoplus_{i=0}^{d}e\Tor^{\Ls}_i(\La_0,M)$ is finite-dimensional. This means that only finitely many direct summands isomorphic to a module $\Ls e\langle m\rangle$, with $m\in\mathbb Z$, occur in $P_\bullet$. By the long exact sequence of the functors $\Tor_i^{\Ls}(\La_0,-)$, if two terms of a short exact sequence of graded modules are $e$-finite, then so is the third.

Let us recall the trace of Hattori and Stallings. Let $A$ be a $k$-algebra, and let $[A,A]$ be the subspace of $A$ spanned by the elements $ab-ba$ with $a,b\in A$. If $g$ is an endomorphism of a finitely generated free $A$-module, given in some basis by the matrix $(a_{ij})$, then $\tr(g)$ is the class of $\sum_ia_{ii}$ in $A/[A,A]$. It does not depend on the basis.

\begin{proposition}\label{prop:trace}
Let $\La=kQ/I$ be a finite-dimensional Koszul algebra, let $\alpha$ be a loop at a vertex $x$ of $Q$, and let $e=e_x$. If the $\Ls$-module $\Ls(\as)^i$ is $e$-finite for all $i\ge1$, then $(\as)^n\ne0$ for all $n\ge1$.
\end{proposition}

\begin{proof}
Let $\overline{\Ls}$ be the quotient of $\Ls$ by the ideal $\Ls(1-e)\Ls$. Let $M$ be an $e$-finite module, and let $P_\bullet$ be a graded projective resolution of $M$ of finite length in which only finitely many shifts of $\Ls e$ occur. We have $\overline{\Ls}\otimes_{\Ls}\Ls e\cong\overline{\Ls}$, and $\overline{\Ls}\otimes_{\Ls}\Ls e_y=0$ for $y\neq x$. Hence $\overline{\Ls}\otimes_{\Ls}P_\bullet$ is a bounded complex of finitely generated free $\overline{\Ls}$-modules. Let $f$ be an $\Ls$-linear endomorphism of $M$, not necessarily homogeneous, and let $f_\bullet$ be a lifting of $f$ to $P_\bullet$. Following \cite{ILP}, we set
\[
\tr_e(f)=\sum_{i\ge0}(-1)^i\,\tr(\mathrm{id}_{\overline{\Ls}}\otimes f_i)\ \in\ \overline{\Ls}/[\overline{\Ls},\overline{\Ls}] .
\]
Since $f_\bullet$ and $P_\bullet$ are unique up to homotopy, $\tr_e(f)$ depends only on $f$. Moreover, by the horseshoe lemma, $\tr_e$ is additive: if $M'$ is a graded submodule of $M$ with $f(M')\subseteq M'$, and if $M'$ and $M/M'$ are $e$-finite, then $\tr_e(f)$ is the sum of the traces of the endomorphisms induced by $f$ on $M'$ and on $M/M'$.

Assume that $(\as)^m=0$ for some $m\ge1$, and let $f$ be the endomorphism $u\mapsto u\as$ of $\Ls e$. It preserves each term of the filtration
\[
\Ls e\supseteq\Ls\as\supseteq\Ls(\as)^2\supseteq\cdots\supseteq\Ls(\as)^m=0 ,
\]
and it induces the zero map on each quotient $\Ls(\as)^i/\Ls(\as)^{i+1}$, where $0\le i<m$ and $(\as)^0=e$. By hypothesis all terms of the filtration are $e$-finite, and so are the quotients. It follows that $\tr_e(f)=0$.

On the other hand, $\Ls e$ is projective, and $\mathrm{id}_{\overline{\Ls}}\otimes f$ is the right multiplication by the class of $\as$ on $\overline{\Ls}$. Hence $\tr_e(f)$ is the class of $\as$ in $\overline{\Ls}/[\overline{\Ls},\overline{\Ls}]$. The algebra $\overline{\Ls}$ is graded, with $\overline{\Ls}_0=ke$ and $\overline{\Ls}_1\cong e\Ls_1e$. Since $e$ is its identity, $[\overline{\Ls},\overline{\Ls}]$ has no nonzero element of degree $1$. As $\as\neq0$ in $e\Ls_1e$, we get $\tr_e(f)\neq0$, a contradiction.
\end{proof}

The hypothesis of Proposition~\ref{prop:trace} is satisfied at every vertex when $\Ls$ is left noetherian. In this way we recover the following result.

\begin{corollary}[\cite{BHLL}]\label{cor:noeth}
Let $\La$ be a finite-dimensional Koszul algebra such that $\Ls$ is left or right noetherian. If $S$ is a simple $\La$-module with $\Ext^1_\La(S,S)\ne0$, then $\Ext^n_\La(S,S)\neq0$ for all $n\ge1$.
\end{corollary}

\begin{proof}
The algebra $\La^{\mathrm{op}}$ is Koszul with Koszul dual $(\Ls)^{\mathrm{op}}$, and the duality $\Hom_k(-,k)$ gives $\Ext^n_\La(S,S)\cong\Ext^n_{\La^{\mathrm{op}}}(\Hom_k(S,k),\Hom_k(S,k))$ for all $n\ge0$. So we may assume that $\Ls$ is left noetherian. Let $S=S_x$, and let $\alpha$ be a loop at $x$. For every $i\ge1$ the module $\Ls(\as)^i$ is finitely generated. Since $\Ls$ is left noetherian of finite global dimension, this module has a finite resolution by finitely generated graded projective modules, and so it is $e_x$-finite. By Proposition~\ref{prop:trace} we have $(\as)^n\ne0$ for all $n\ge1$, and the result follows from \eqref{eq:ext}.
\end{proof}

\end{document}